\documentclass{amsart}
\usepackage{amsmath,amssymb,amsthm,amsrefs}
\usepackage[a4paper,margin=27mm]{geometry}
\usepackage{lineno}
\usepackage[hidelinks]{hyperref}
\font\cyreight=wncyr8

\newtheorem{theorem}{Theorem}[section]
\newtheorem{maintheorem}{Theorem}
\newtheorem{maincorollary}[maintheorem]{Corollary}
\newtheorem{lemma}[theorem]{Lemma}

\newtheorem{proposition}[theorem]{Proposition}
\theoremstyle{remark}
\newtheorem{remark}[theorem]{Remark}
\newtheorem{example}[theorem]{Example}
\DeclareMathOperator{\gr}{gr}
\DeclareMathOperator{\wt}{wt}
\DeclareMathOperator{\ad}{ad}
\DeclareMathOperator{\Ad}{Ad}
\newcommand{\Q}{\mathbb Q}
\newcommand{\Z}{\mathbb Z}
\newcommand{\N}{\mathbb N}
\newcommand{\m}{\mathfrak m}
\newcommand{\z}{\mathfrak z}
\newcommand{\jd}{\mathfrak j}
\newcommand{\lcs}{\mathfrak l}
\newcommand{\cF}{\mathfrak F}
\newcommand{\fM}{\mathfrak M}
\newcommand{\fI}{\mathfrak I}
\newcommand{\fA}{\mathfrak A}

\title{Algebraic growth of groups and Vershik's conjecture}
\date{12 December 2026}
\author{Laurent Bartholdi}
\address{Institut Camille Jordan, Université de Lyon 1 \textsl{and} Section de Mathématiques, Université de Genève}
\email{laurent.bartholdi@gmail.com}
\thanks{The author gratefully acknowledges support from the SNSF Advanced Grant TMAG-2\_216487/1.}

\begin{document}
\begin{abstract}
The algebraic growth of a group is the codimension of the $n$th power
of its augmentation ideal, and is a lower bound for the word growth. We
construct two-generated (locally nilpotent)-by-cyclic groups realizing
every sufficiently regular growth between $\exp(\sqrt n)$ and $\exp(n)$.
Examples include $\exp(n^\alpha)$ for $\frac12\le\alpha\le1$,
$\exp(n\exp(-(\log n)^s))$ for $0<s<1$, and $\exp(n/(\log n)^\beta)$ for
$\beta>0$, up to constant factors in the exponent. Exponential growth
refutes a conjecture by Vershik.
\end{abstract}
\maketitle

The \emph{geometric} growth of a group is a powerful invariant introduced in the 1950's~\cite{svarts:growth}. For a finitely generated group $G$, with given generating set $S$, its \emph{growth function} is the function
\[\gamma_S(n)=\#\{g\in G:g=s_1\cdots s_m,s_i\in S,m\le n\}.\]
Up to identifying $\gamma,\gamma'$ when $\gamma(n)\le \gamma'(Cn)$ and $\gamma'(n)\le\gamma(Cn)$ for some $C\in\N$, it is independent of the choice of $S$. A large part of geometric group theory was developed around this notion, trying to understand which growth behaviour is (im)possible, and what entailments it has on the structure of $G$. Subexponential growth implies amenability, and a landmark theorem by Gromov equates polynomial growth with virtual nilpotency. A conjecture by Grigorchuk asserts that no group has growth between polynomial and $\exp(\surd n)$.

\emph{Algebraic} growth is defined without reference to a generating set. Consider a field\/ $\Bbbk$ and the augmentation ideal $\varpi$ in the group ring $\Bbbk G$, and define
\[\gamma_\Bbbk(n)=\dim_\Bbbk(\Bbbk G/\varpi^{n+1}).\]
This function only depends on the characteristic of\/ $\Bbbk$.
By a result of Grigorchuk~\cite{grigorchuk:hp} that we recall in Lemma~\ref{lem:le}, $\gamma_\Bbbk(n)\le\gamma_S(n)$ for every generating set $S$. This inequality is often strict; for example, by~\cite{petrogradsky:polynilpotent} solvable groups have subexponential algebraic growth, but exponential word growth when $G$ is not virtually nilpotent~\cites{milnor:solvable,wolf:solvable}. Worse, the $p$-congruence subgroup of\/ $\operatorname{SL}_3(\Z)$ is non-amenable, but $\gamma_{\mathbb F_p}$ grows polynomially (and $\bigcap\varpi^n=0$ in its group ring over $\mathbb F_p$). Vershik asked for a converse implication, and conjectured that, when $G$ is amenable, the dimension of $\varpi^n/\varpi^{n+1}$ grows subexponentially, for $\varpi$ the augmentation ideal of\/ $\Z G$ \cite{vershik:amenability}*{p.~326}. The corresponding question is asked over every field in \cite{bartholdi-g:lie}*{Problem~4.1}, and over $\mathbb F_p$ in \cite{ershov:gssurvey}*{Question~14.1}. Whether one measures the abelian group $\varpi^n/\varpi^{n+1}$ by its torsion-free rank or by its minimal number of generators, and whatever the field, exponential growth of $\gamma_\Q$ gives a counterexample.

We consider the algebraic growth of certain elementary amenable groups, and show that, even in this restricted setting, a large number of algebraic growth behaviours are possible, including exponential; so Vershik's conjecture is false:
\begin{maintheorem}\label{thm:alggrowth}
  Let $\xi\colon[1,\infty)\to[1,\infty)$ be a nondecreasing function such
that $\log\xi$ is a concave function of $\log n$, with derivative at most
$\frac12$. Then there is a two-generated (locally nilpotent)-by-cyclic group whose algebraic growth satisfies
\[\log\gamma_\Q(n)\asymp n/\xi(n).\]
Here and below `$\asymp$' means that the ratio remains bounded away from $0$ and $\infty$. In particular, algebraic growth of order $\exp(n^\beta)$ with $\beta\in[\frac12,1]$, of order $\exp(n/\log(n)^\beta)$, $\exp(n/\log\log n)$, etc.\ are possible.
\end{maintheorem}

Note that $\gamma_\Q$ is the growth of an associated graded to the group ring $\Q G$, which is the universal enveloping algebra of a Lie algebra. As such, growth strictly between polynomial and $\exp(n^{1/2})$ is impossible; see~\S\ref{ss:lcs}. Our Theorem~\ref{thm:alggrowth} therefore seems optimal. For further restrictions on the growth functions of finitely generated Lie algebras, and of their universal enveloping algebras, see~\cites{greenfeld:liejordan,greenfeld:gaps}.

\begin{maincorollary}\label{cor:exp}
The two-generated group
\[
 G=\bigl\langle t,g\bigm|\gamma_{2^r+1}(\langle g,g^t,\dots,g^{t^r}\rangle)
 \text{ for all }r\ge1\bigr\rangle
\]
is (locally nilpotent)-by-cyclic, and has exponential algebraic growth
for every field; in fact $\gamma_\Bbbk(n)\ge\lambda^n$ for the positive
root $\lambda\approx1.38$ of $\lambda^4-\lambda^3-1$.
\end{maincorollary}
This is the maximal group in which any $r+1$ consecutive conjugates of
$g$ by powers of $t$ generate a nilpotent group of class at most $2^r$.
It suffices to prove
the estimate for $\gamma_\Q$, since $\gamma_\Bbbk\ge\gamma_\Q$; we do so
in~\S\ref{sec:monomial}, by an explicit count in a quotient of $G$,
realized in the group of units of a monomial algebra. In positive
characteristic, $\gamma_\Bbbk$ may be much larger than $\gamma_\Q$: for
the $p$-congruence subgroup of\/ $\operatorname{SL}_3(\Z)$ considered
above, we have $\gamma_\Q=1$, because its lower central factors are
finite, whereas $\gamma_{\mathbb F_p}$ is unbounded. In general,
$\gamma_{\mathbb F_p}(n)-\gamma_\Q(n)$ is the dimension of the
$p$-torsion of\/ $\Z G/\varpi^{n+1}$; see Lemma~\ref{lem:le}. We do not
know whether this torsion vanishes for the groups of
Theorem~\ref{thm:alggrowth}.

Our result may be phrased in terms of lower central quotients of $G$:
\begin{maintheorem}\label{thm:main}
Let $\eta\colon[1,\infty)\to[0,\infty)$ be a nondecreasing function
such that $\eta(u)/u$ is nonincreasing, and put
$B(u)=\exp\int_1^u\eta(v)\,dv/v$. Then there are a two-generated (locally nilpotent)-by-cyclic group $G$ and $D\ge1$ such that, for all large $n$,
\[
 B(n/D)/D\le\dim_\Q\bigl(\gamma_n(G)/\gamma_{n+1}(G)\otimes\Q\bigr)\le DB(Dn).
\]
\end{maintheorem}

Theorem~\ref{thm:alggrowth} follows from Theorem~\ref{thm:main}:
these dimensions determine $\gamma_\Q$, up to a
constant factor in the exponent (Lemma~\ref{lem:pbw}), and the functions
$\xi$ and $B$ correspond to each other under a Legendre transform;
see the end of~\S\ref{ss:lcs}. For $\xi(n)=n^{1-\beta}$, the function $B$ is
bounded by a power of $u$, and the group that we construct is then
nilpotent-by-cyclic (Remark~\ref{rem:nilpotent}); so the growth types
$\exp(n^\beta)$ with $\frac12\le\beta<1$ of
Theorem~\ref{thm:alggrowth} are attained by solvable groups.

\subsection*{Sketch}
We begin, in~\S\ref{ss:lcs}, with the general relations between
$\gamma_\Q$, $\gamma_\Bbbk$, $\gamma_S$ and the lower central series, and
with the deduction of Theorem~\ref{thm:alggrowth} from
Theorem~\ref{thm:main}. Then~\S\ref{sec:monomial} introduces the
monomial algebras on which everything rests, and proves
Corollary~\ref{cor:exp}; that proof is elementary, and independent of
the rest of the article.

For Theorem~\ref{thm:main}, our groups have the form
$G=\langle t,\exp y\rangle\le\exp\m\rtimes\langle t\rangle$, where $\m$
is a locally nilpotent Lie algebra over $\Q$, generated by the translates
$y_i=T^iy$ of an element $y$ under an automorphism $T$, and $t$ acts on
$\exp\m$ by $T$. In~\S\ref{sec:groups} we filter $\m$ by giving
$(T-1)^ay$ the weight $a+1$, and show that the
dimension of $\gamma_n(G)/\gamma_{n+1}(G)\otimes\Q$ is the dimension
$b(n)$ of the $n$th
quotient of this filtration. The problem thus becomes one about Lie
algebras.

Our Lie algebras come from the monomial algebras
of~\S\ref{sec:monomial}: a nondecreasing
sequence $c$ of positive integers defines an algebra $\fM_0$, generated
by the $y_i$, in which every product of $c(r)+1$ generators whose
consecutive indices differ by less than $r$ vanishes; and a cover $\fM_1$
of $\fM_0$, in which these products are only annihilated by all
generators. Let $\m_0$ and $\m_1$ be the Lie subalgebras generated by the
$y_i$, in~\S\ref{sec:construction}. In~\S\ref{sec:words} we compute the dimensions $b_0(n)$ and
$b_1(n)$ of their filtration quotients, up to dilation of $n$: brackets
of length $k$ occur in weight $n$ essentially when
$k\sum1/c(r)\preccurlyeq n$, the sum being over the $r$ with $c(r)<k$ in
$\m_0$ and $c(r)<k-1$ in $\m_1$; and there are then about $\binom n{k-1}$
of them. The upper bound comes from Engel-type identities, and the lower
bound from explicit linear functionals on a skew Laurent polynomial ring.
As $\m_1$ allows one more length than $\m_0$, we may choose $c$,
in~\S\ref{sec:ranks}, in such a manner that $b_0$ lies slightly below
the target $B$, and $b_1$ slightly above.

To interpolate, we use that the kernel $\z$ of $\m_1\to\m_0$ is central,
and that its associated graded is a free module over $\Q[T-1]$
(Lemma~\ref{lem:free}). The quotient $\m$ of $\m_1$ by the
$\Q[T^{\pm1}]$-span of lifts of some free generators is therefore a Lie
algebra in which exactly the other free generators survive. Retaining
them greedily, as long as fewer than $B(n)$ have been retained in weight
at most $n$, produces $b(n)$ between $B(n/D)$ and $DB(Dn)$
(Lemma~\ref{lem:select}).

Finally,~\S\ref{sec:upper} is independent of the rest of the article: it
gives a criterion for algebraic growth at most $\exp(n^\alpha)$, with
$\alpha<1$, over fields of positive characteristic, and applies it to
some self-similar groups, among which the Basilica group.

\subsection*{Notation}
We write $f\preccurlyeq g$ if $\sup f/g<\infty$, and $f\asymp g$ if
$f\preccurlyeq g\preccurlyeq f$; all such comparisons concern large
arguments. Brackets are
left-normed, and group commutators are $[g,h]=ghg^{-1}h^{-1}$.

\section{Algebraic growth and lower central series}\label{ss:lcs}
\begin{lemma}[Grigorchuk~\cite{grigorchuk:hp}]\label{lem:le}
Consider a group $G$ generated by a finite set $S$, and a field\/
$\Bbbk$. Then $\gamma_\Q(n)\le\gamma_\Bbbk(n)\le\gamma_S(n)$. More
precisely, $\gamma_\Bbbk(n)-\gamma_\Q(n)$ vanishes if\/ $\Bbbk$ has
characteristic $0$, and is the dimension of the $p$-torsion
$\{a:pa=0\}$ of\/ $\Z G/\varpi^{n+1}$ if\/ $\Bbbk$ has characteristic
$p>0$.
\end{lemma}
\begin{proof}
In $\Z G$ the elements $s-1$, $s\in S$, generate $\varpi$ as a left
ideal. Iterating $\Z G=\Z+\varpi$ shows that
$A=\Z G/\varpi^{n+1}$ is spanned over $\Z$ by products of at most $n$
such differences. Expanding them shows that the radius-$n$ ball spans
$A$; so $\Bbbk G/\varpi^{n+1}=\Bbbk\otimes A$ has dimension at most
$\gamma_S(n)$. The structure theorem for finitely generated abelian
groups gives
\[
 \dim_\Bbbk(\Bbbk\otimes A)=\dim_\Q(\Q\otimes A)+
 \begin{cases}\dim_{\mathbb F_p}\{a\in A:pa=0\}
   &\text{if }\operatorname{char}\Bbbk=p>0,\\
 0&\text{if }\operatorname{char}\Bbbk=0.
 \end{cases}
 \qedhere
\]
\end{proof}

Put $\lcs_n(G)=(\gamma_n(G)/\gamma_{n+1}(G))\otimes\Q$. Their sum $\lcs(G)$
is a graded Lie algebra, generated by $\lcs_1(G)$. Quillen's
theorem~\cite{quillen:ab} identifies $\gr_\varpi\Q G$ with its enveloping
algebra, and the Poincar\'e--Birkhoff--Witt theorem gives
\begin{equation}\label{eq:PBW}
 \gr_\varpi\Q G\cong U(\lcs(G)),\qquad
 \sum_{n\ge0}\gamma_\Q(n)z^n
 =\frac1{1-z}\prod_{n\ge1}(1-z^n)^{-\dim \lcs_n(G)}.
\end{equation}
If $\lcs(G)$ is finite-dimensional, then
$\gamma_\Q$ grows polynomially. Otherwise $\lcs_n(G)\ne0$ for all $n$, so
$\gamma_\Q(n)$ is at least the number of partitions of the integers up to
$n$, and $\log\gamma_\Q(n)\succcurlyeq\sqrt n$.

The following estimate makes the generalized partition problem in
\eqref{eq:PBW} explicit. See also \cite{petrogradsky:growth2}.

\begin{lemma}\label{lem:pbw}
Consider a finitely generated group $G$, a nondecreasing function
$B\colon[1,\infty)\to[1,\infty)$, and $D\ge1$ with
$B(n/D)\preccurlyeq\dim \lcs_n(G)\preccurlyeq B(Dn)$. Then
\[
 \log\gamma_\Q(n)\asymp
 \sup_{u\ge1}\frac nu\log\Bigl(1+\frac{u^2B(u)}n\Bigr).
\]
\end{lemma}
\begin{proof}
Write $b_j=\dim \lcs_j(G)$, $F(n)=\gamma_\Q(n)$ and
$H(z)=\prod_{j\ge1}(1-z^j)^{-b_j}$. Fix $N$ and write $N\rho$ for the
supremum in the statement. It is finite since finite generation gives
$b_j\le(\dim\lcs_1(G))^j$ and hence $B(u)\le e^{Cu}$ for some $C$.
The definition gives $B(v)\le N(e^{\rho v}-1)/v^2$. With
$v=\max(u,1/\rho)$, monotonicity yields
\[
 B(u)\le eN\rho^2 e^{\rho u}.
\]
Put $s=2D\rho$ and $\ell(t)=-\log(1-e^{-t})$. The function
$e^{t/2}\ell(t)=\sum_{k\ge1}e^{-(k-1/2)t}/k$ is decreasing and has
finite integral. Since $b_j\preccurlyeq B(Dj)$, comparison with its integral
gives
\[
 \log H(e^{-s})=\sum_j b_j\ell(sj)
 \preccurlyeq N\rho^2\sum_j e^{sj/2}\ell(sj)\preccurlyeq N\rho^2/s.
\]
Thus $F(N)\le e^{sN}H(e^{-s})$ gives $\log F(N)\preccurlyeq N\rho$.

Conversely, put $q=\log F(N)$ and $s=2q/N$. Since $U(\lcs(G))$ is
generated in degree one, $F(i+j)\le F(i)F(j)$; in particular
$s\le2\log F(1)$. The terms of $H(e^{-s})$ of degree in $[kN,(k+1)N)$
have sum at most $e^{-skN}F((k+1)N)\le e^{(1-k)q}$, so
$\log H(e^{-s})\le q+\log2$ for large $N$. Choose $j_0$ such that
$b_j\succcurlyeq B(j/D)$ for all $j\ge j_0$, and put
$L=\lceil Du\rceil+j_0$. Since $\ell(t)\ge e^{-t}$ and $s$ is bounded,
\[
 \log H(e^{-s})\ge\sum_{j\ge L}b_je^{-sj}
 \succcurlyeq B(u)\frac{e^{-sL}}{1-e^{-s}}\succcurlyeq B(u)e^{-Dsu}/s.
\]
Thus $u^2B(u)/N\preccurlyeq(su)^2e^{Dsu}$; and since
$\log(1+Ct^2e^{Dt})\preccurlyeq t$ for $t\ge0$, we get
$N\rho\preccurlyeq Ns=2q$.
\end{proof}

\begin{proof}[Proof of Theorem~\ref{thm:alggrowth} from Theorem~\ref{thm:main}]
Put $h(v)=\log\xi(e^v)$ for $v\ge0$, and set
\[
 \psi(u)=\inf_{v\ge0}\{v-2h(v)+u e^{-h(v)}\}.
\]
Since $h'\le1/2$, the intercept $v-2h(v)$ is bounded below.
The infimum of these increasing affine functions is finite, nondecreasing
and concave. Moreover, $\psi(e^z)$ is convex in $z$, since
$v-2h(v)+e^{z-h(v)}$ is jointly convex in $(v,z)$.
Thus $\eta(u)=u\psi'(u)$ satisfies Theorem~\ref{thm:main}, with
$B(u)=e^{\psi(u)-\psi(1)}$. A constant multiplier of $B$ changes the
supremum in Lemma~\ref{lem:pbw} by at most a constant factor, so we may
use $e^\psi$ there.

Fix $n$, write $a=\log n$ and $x=\xi(n)$. Taking $v=a$ gives
$u^2e^{\psi(u)}/n\le(u/x)^2e^{u/x}$. Since
$\log(1+t^2e^t)\le3t$, the supremum is at most $3n/x$.
For the reverse inequality, put $d=h'(a)$. If $d>0$, set $K=1/d-2\ge0$ and
take $u=x(1+K)$. For every $v$ write $z=h(v)-h(a)$. Concavity gives
$z\le d(v-a)$, and therefore
\[
 v-2h(v)+u e^{-h(v)}
 \ge a-2h(a)+Kz+(1+K)e^{-z}\ge a-2h(a)+K,
\]
by $z+e^{-z}\ge1$. It follows that $u^2e^{\psi(u)}/n\ge(1+K)^2e^K$.
As $\log(1+(1+K)^2e^K)\succcurlyeq1+K$ for $K\ge0$, this value of $u$
gives the required lower bound $\succcurlyeq n/x$.
If $d=0$, concavity and monotonicity make $x$ the maximum of $\xi$.
Then $\psi(u)\ge u/x+\inf_v(v-2h(v))$, and letting $u\to\infty$ gives
the same lower bound.
\end{proof}

\section{Monomial algebras, and a proof of Corollary~\ref{cor:exp}}\label{sec:monomial}
Fix a nondecreasing sequence $c$ of positive integers. In the free algebra $\cF=\Q\langle y_i:i\in\Z\rangle$, with
augmentation ideal $\cF_+$ and shift $Ty_i=y_{i+1}$, consider the
monomial ideal
\[
 \fI=\bigl(y_{i_0}y_{i_1}\cdots y_{i_{c(r)}}:\ r\ge1,\
 |i_j-i_{j-1}|<r\text{ for }1\le j\le c(r)\bigr)
\]
and the algebras $\fM_0=\cF/\fI$ and $\fM_1=\cF/(\cF_+\fI+\fI\cF_+)$.
Thus every product of $c(r)+1$ generators whose consecutive indices
differ by less than $r$ vanishes in $\fM_0$, and is annihilated by
$\cF_+$ in $\fM_1$. The algebra $\fM_1$ is only needed from
Section~\ref{sec:construction} on; in this section, the reader may take
$\varepsilon=0$ throughout.

Fix $\varepsilon\in\{0,1\}$, and consider the skew Laurent polynomial
ring $\fA=\fM_\varepsilon[t^{\pm1};T]$, in which $ta=T(a)t$ for all
$a\in\fM_\varepsilon$. Thus $y_i=t^iyt^{-i}$ with $y=y_0$; let $\varpi_\fA$ be the ideal of $\fA$ generated by $t-1$ and
$y$. A tuple $(d_1,\dots,d_{k-1})$ of nonnegative integers is
\emph{admissible} if, for every $r$, any $c(r)$ consecutive entries,
other than the whole tuple if $\varepsilon=1$, include one that is at
least $2r-1$.

We consider words $w$ in two letters $x,y$, and write $w(a,b)$ for the
product obtained by substituting elements $a,b$ of a ring for $x,y$. The
degree of a word is its number of letters. The word
$x^{d_0}yx^{d_1}y\cdots x^{d_{k-1}}y$, of degree $k+\sum_id_i$, is
admissible if $(d_1,\dots,d_{k-1})$ is.

\begin{lemma}\label{lem:functional}
For every admissible word $w$ of degree $n$, some linear functional
$\Lambda_w$ on $\fA$ vanishes on $\varpi_\fA^{n+1}$, takes the value $1$ on
$w(t-1,y)$, and vanishes on $w'(t-1,y)$ for all other words $w'$ of
degree $n$.
\end{lemma}
\begin{proof}
Set $r_0=0$ and $r_i=\lceil d_i/2\rceil-1$ for $1\le i<k$. The ring
$\fA$ is spanned by the monomials $t^{a_0}yt^{a_1}\cdots yt^{a_l}$, which are
independent before the monomial relations are imposed. Let $\Lambda_w$
vanish on those with $l\ne k$, and set
\[
 \Lambda_w(t^{a_0}yt^{a_1}\cdots yt^{a_k})
 =\prod_{i<k}\binom{a_i+r_i}{d_i}.
\]
A monomial killed by the relations contains, properly if
$\varepsilon=1$, a factor $yt^{h_1}y\cdots t^{h_{c(r)}}y$ with all $|h_j|<r$. Then
$c(r)<k-\varepsilon$, and the $h_j$ are $c(r)$ consecutive exponents
$a_i$ with $1\le i<k$. Admissibility supplies one with $d_i\ge2r-1$, so
$r_i\ge r-1$ and $0\le a_i+r_i\le2r_i<d_i$; thus
$\binom{a_i+r_i}{d_i}=0$, and $\Lambda_w$ descends to $\fA$.

The product above is a polynomial in $a_0,\dots,a_{k-1}$, of degree
$d_i$ in $a_i$ and of total degree $n-k$. Write $\Delta$ for the
difference operator $f(a)\mapsto f(a+1)-f(a)$, which lowers degrees.
Inserting a factor $t-1$ in a monomial, next to $t^{a_i}$, applies $\Delta$
to this polynomial, in the variable $a_i$. Now $\varpi_\fA^{n+1}$ is
spanned by monomials in which $n+1$ factors $t-1$ or $y$ have been
inserted. If the result has $k$ factors $y$, then at least $n+1-k$ of these factors
are $t-1$, and that many applications of $\Delta$ annihilate the
polynomial; so $\Lambda_w$ vanishes on $\varpi_\fA^{n+1}$. Finally,
consider a word $w'$ of degree $n$. If it does not have $k$ letters $y$,
then $\Lambda_w$ vanishes on $w'(t-1,y)$. Otherwise
$w'=x^{e_0}yx^{e_1}\cdots yx^{e_k}$, and $\Lambda_w$ maps $w'(t-1,y)$ to
$0$ if $e_k>0$, and else to the value at $a=0$ of
$\prod_{i<k}\Delta^{e_i}\binom{a+r_i}{d_i}$. As
$\sum_ie_i=n-k=\sum_{i<k}d_i$, this value is $0$ unless $e_i=d_i$ for
all $i<k$, namely $w'=w$, in which case it is $1$.
\end{proof}

\begin{proof}[Proof of Corollary~\ref{cor:exp}]
The conjugates of $g$ by powers of $t$ generate a normal subgroup of
$G$, with cyclic quotient. Any finitely many of them lie among $r+1$
consecutive ones, for some $r$, and these generate a nilpotent subgroup;
so $G$ is (locally nilpotent)-by-cyclic.

Take $c(r)=2^{r-1}$ and $\varepsilon=0$. As $c(1)=1$, we have $y^2=0$,
so $1+y$ is invertible in $\fA$, and its conjugates by powers of $t$ are
the $1+y_i$. Every product of $2^r+1$ generators with indices among
$r+1$ consecutive integers vanishes; so $r+1$ consecutive elements
$1+y_i$ generate a nilpotent group of class at most $2^r$. There is
therefore a homomorphism $G\to\fA^\times$ mapping $t$ to $t$ and $g$ to
$1+y$. It extends to a homomorphism $\Q G\to\fA$, which maps $\varpi^m$ into $\varpi_\fA^m$, and $w(t-1,g-1)$ to
$w(t-1,y)$ for each word $w$. By Lemma~\ref{lem:functional}, the
elements $w(t-1,g-1)$, for $w$ ranging over the admissible words of
degree $m$, are therefore linearly independent in
$\varpi^m/\varpi^{m+1}$. So
$\gamma_\Q(n)=\sum_{m\le n}\dim(\varpi^m/\varpi^{m+1})$ is greater
than the number of admissible words of degree at most $n$.

It remains to count admissible words. Write $\nu$ for the $2$-adic
valuation. Any $2^{r-1}$ consecutive integers include a multiple of
$2^{r-1}$, so the tuples $(d_1,\dots,d_{k-1})$ with $d_i\ge2\nu(i)+1$ for
all $i$ are admissible. With each subset $\{n_1<\dots<n_k\}$ of
$\{1,\dots,n\}$ such that $n_{i+1}-n_i\ge4$ for all $i$, associate the
word $x^{d_0}y\cdots x^{d_{k-1}}y$ with
\[
 d_0=n_1-1,\qquad d_i=2\nu(i)+1+(n_{i+1}-n_i-4)\quad\text{for }0<i<k.
\]
The word determines the subset, and has degree
$n_k-2(k-1)+2\sum_{0<i<k}\nu(i)\le n_k$, because
$\sum_{0<i<k}\nu(i)=\sum_{j\ge1}\lfloor(k-1)/2^j\rfloor\le k-1$. Hence
$\gamma_\Q(n)$ is at least the number $a(n)$ of such subsets, the empty
one included. Now $a(n)=n+1\ge\lambda^n$ for $n\le3$, and
$a(n)=a(n-1)+a(n-4)$ for $n\ge4$, according to whether the subset
contains $n$; so $a(n)\ge\lambda^n$ by induction, because
$\lambda^4=\lambda^3+1$. Lemma~\ref{lem:le} concludes.
\end{proof}

\section{Rings and groups}\label{sec:groups}
Throughout, $\m$ is a Lie algebra over $\Q$, graded by length, with a
graded automorphism $T$, and generated by the elements $y_i=T^iy$
($i\in\Z$) of length one. Put $V=\Q[T^{\pm1}]y$ and $y^{(a)}=(T-1)^ay$, and
let $\m_{\ge n}$ be the span of all $k$-fold brackets of elements of
$(T-1)^{a_1}V,\dots,(T-1)^{a_k}V$ with $\sum_i(a_i+1)\ge n$. This
\emph{weight} filtration is multiplicative, and $T-1$ raises weight, as
one sees by writing $T[v_1,\dots,v_k]=[Tv_1,\dots,Tv_k]$ with
$Tv_i=v_i+(T-1)v_i$. Since $(T-1)^aV=\Q y^{(a)}+(T-1)^{a+1}V$, the space
$\gr_n\m=\m_{\ge n}/\m_{\ge n+1}$ is spanned by the classes of the
left-normed brackets $[y^{(a_1)},\dots,y^{(a_k)}]$ with $\sum_i(a_i+1)=n$.
It is graded by length, and its part of length $k$ has dimension at most
$\binom{n-1}{k-1}$, the number of compositions of $n$ into $k$ positive
parts $a_i+1$. We write
$b(n)=\dim\gr_n\m$.

Suppose moreover that $\m$ is locally nilpotent, and write $\exp\m$ for
its Baker--Campbell--Hausdorff group. With $t$ acting on $\exp\m$ by
$T$, we associate with $\m$ the group
\begin{equation}\label{eq:group}
 G=\langle t,\exp y\rangle\le\Gamma=\exp\m\rtimes\langle t\rangle.
\end{equation}
The subgroup $G\cap\exp\m$ is locally nilpotent, so $G$ is
(locally nilpotent)-by-cyclic, and in particular elementary amenable. The weight
filtration of $\m$ corresponds
to the lower central series of $G$:

\begin{lemma}\label{lem:exact}
Write $X,Y\in\lcs_1(G)$ for the classes of $t,\exp y$, and set
$Y_a=(\ad X)^aY$. For $n\ge2$, there is an isomorphism
\[
 \gr_n\m\to\lcs_n(G),\qquad
 [y^{(a_1)},\dots,y^{(a_k)}]\mapsto[Y_{a_1},\dots,Y_{a_k}].
\]
In particular, $\dim\lcs_n(G)=b(n)$ for $n\ge2$.
\end{lemma}
\begin{proof}
The Lie subalgebra generated by the $Y_a$ is stable under $\ad X$, and
together with $X$ it spans $\lcs(G)$; so the brackets
$[Y_{a_1},\dots,Y_{a_k}]$ with $\sum_i(a_i+1)=n$ span $\lcs_n(G)$. We
construct linear maps $\gr_n\m\to \lcs_n(G)$ and $\lcs_n(G)\to\gr_n\m$
exchanging them with the classes of the $[y^{(a_1)},\dots,y^{(a_k)}]$; these
maps are then mutually inverse.

For a finite interval $I\subset\Z$, the subgroup generated by the
$g_i=\exp y_i$ with $i\in I$ has rational Malcev completion $\exp\m_I$,
where $\m_I$ is the Lie subalgebra generated by these $y_i$; see
\cite{segal:polycyclic}*{Chapter~6}. Its homomorphism to the uniquely
divisible nilpotent group $1+\varpi/\varpi^{n+1}\subset\Q G/\varpi^{n+1}$
therefore extends uniquely to $\exp\m_I$. Taking logarithms and the union
over $I$ gives a Lie homomorphism $\phi\colon\m\to\varpi/\varpi^{n+1}$
with $\phi(y_i)=\log g_i$ and $\phi(Tz)=t\phi(z)t^{-1}$. Since
$(\Ad(t)-1)u=[t-1,u]t^{-1}$, the map $\phi$ sends $\m_{\ge a}$ into
$\varpi^a/\varpi^{n+1}$; since $\log g_0\equiv g_0-1\pmod{\varpi^2}$, the
symbol of $\phi(y^{(a)})$ is the image of $Y_a$ under Quillen's injection
$\lcs(G)\hookrightarrow\gr_\varpi\Q G$. So the symbol of $\phi$ induces the
first map.

For the second map, consider $u\in\m_{\ge a}$ and $v\in\m_{\ge b}$. The
Baker--Campbell--Hausdorff formula gives
\begin{gather*}
 \log(e^ue^v)\equiv u+v\pmod{\m_{\ge a+b}},\qquad
 \log[e^u,e^v]\equiv[u,v]\pmod{\m_{\ge a+b+1}},\\
 \log[t,e^u]\equiv(T-1)u\pmod{\m_{\ge a+2}};
\end{gather*}
for the last one, $[t,e^u]=e^{u+d}e^{-u}$ with $d=(T-1)u\in\m_{\ge a+1}$,
and the terms of the formula beyond $d$ are brackets involving both $d$
and $u$. So the $\exp\m_{\ge n}$ with $n\ge2$ are normal subgroups of
$\Gamma$; the first one contains $[\Gamma,\Gamma]$, and
$[\Gamma,\exp\m_{\ge n}]\subseteq\exp\m_{\ge n+1}$. Hence
$\gamma_n(G)\subseteq\exp\m_{\ge n}$, and $e^u\mapsto u$ induces a linear
map $\lcs_n(G)\to\gr_n\m$. Now $[Y_{a_1},\dots,Y_{a_k}]$ is the class of
an iterated commutator of $t$ and $e^y$; by the last two congruences,
the logarithm of that commutator is congruent to
$[y^{(a_1)},\dots,y^{(a_k)}]$ modulo $\m_{\ge n+1}$.
\end{proof}

\section{The construction}\label{sec:construction}
The construction depends on two ingredients: a nondecreasing sequence
$c$ of positive integers, as in Section~\ref{sec:monomial}, and a
nondecreasing function $B\colon[1,\infty)\to[1,\infty)$. Out of them we build a
specific Lie algebra $\m$ as in Section~\ref{sec:groups}.

For $\varepsilon\in\{0,1\}$, let $\m_\varepsilon$ be the Lie
subalgebra generated by the $y_i$ in the algebra $\fM_\varepsilon$ of
Section~\ref{sec:monomial}. These Lie algebras are as in
Section~\ref{sec:groups}, and we write $b_\varepsilon(n)$ for
$\dim\gr_n\m_\varepsilon$. They are locally nilpotent, since products of
$c(r)+2$ generators with indices among $r$ consecutive integers vanish
already in $\fM_1$. The kernel $\z$ of $\m_1\to\m_0$ is central, because
$\cF_+$ annihilates the kernel of $\fM_1\to\fM_0$ on both sides.

\begin{lemma}\label{lem:free}
Filter $\z$ by the $\z\cap(\m_1)_{\ge n}$. Then $T-1$ induces an
operator on $\gr\z$, raising weight by one, and $\gr\z$ is a free
$\Q[T-1]$-module, on a basis homogeneous in weight and length.
\end{lemma}
\begin{proof}
The derivation $\partial$ of $\cF$ given by $\partial y_i=iy_i$ preserves
monomial ideals, so it acts on $\fM_1$, $\m_1$ and $\z$. As
$\partial(f(T)y)=Tf'(T)y$ for any Laurent polynomial $f$, it maps
$(T-1)^aV$ into $(T-1)^{a-1}V$ for $a\ge1$ and lowers weight by at most
one. Moreover, $[\partial,T-1]=\ell T$ in length $\ell$. On the
length-$\ell$ part of $\gr\z$, where weights are at least $\ell$,
$\partial$ therefore induces a locally nilpotent operator lowering weight
by one; and $[\partial,T-1]=\ell$ there, because $T$ induces the
identity on $\gr\z$. To see that $T-1$ is injective on $\gr\z$, suppose
$(T-1)z=0\ne z$ and let
$\partial^jz$ be the last nonzero iterate. Then
$0=\partial^{j+1}(T-1)z=(j+1)\ell\,\partial^jz$. By induction on weight, a
basis of a complement of $(T-1)\gr\z$ in $\gr\z$, homogeneous in weight and
length, is then a free basis.
\end{proof}

Fix such a basis $(\beta_i)$ of $\gr\z$, write $\wt(\beta_i)$ for the
weight of $\beta_i$, and choose lifts $z_i\in\z$ of the $\beta_i$,
homogeneous in length. Examine the $\beta_i$ in order of weight, and
retain $\beta_i$ if fewer than $B(\wt(\beta_i))$ of them have been
retained before. Let $\jd$ be the $\Q[T^{\pm1}]$-span of the lifts of
the discarded $\beta_i$, and set
\begin{equation}\label{eq:m}
 \m=\m_1/\jd.
\end{equation}
Write $e(n)$ for the number of retained $\beta_i$ with
$\wt(\beta_i)\le n$.

\begin{lemma}\label{lem:central}
The space $\jd$ is a $T$-stable ideal of $\m_1$, graded by length, and
\[
 b(n)=b_0(n)+e(n),\qquad b_1(n)=b_0(n)+\#\{i:\wt(\beta_i)\le n\}.
\]
\end{lemma}
\begin{proof}
The span $\jd$ is central, hence an ideal; it is $T$-stable and graded
by length. If $f(T)=(T-1)^ag(T)$ with $g(1)\ne0$, then $f(T)z_i$ has
initial form $g(1)(T-1)^a\beta_i$; and in a finite sum
$\sum_if_i(T)z_i$, the terms of least weight are independent, by
freeness. Hence $\gr\jd$ is the sum of the $\Q[T-1]\beta_i$ over the
discarded $\beta_i$, while $\gr\z$ is the sum over all $\beta_i$; and
each summand contributes one dimension in every weight
$n\ge\wt(\beta_i)$. The filtrations on $\jd$ and $\z$ are induced from
$\m_1$, and those on $\m$ and $\m_0$ are quotient filtrations, so the
associated graded spaces form exact sequences, which give both formulas.
\end{proof}

Thus $\m$ is as in Section~\ref{sec:groups}, and is locally nilpotent;
let $G$ be the associated group \eqref{eq:group}.

\begin{lemma}\label{lem:select}
Suppose that, for some $C\ge1$ and all large $n$,
\[
 4b_1(\lfloor n/C\rfloor)\le b_1(n)\quad\text{and}\quad
 2B(n/C)\le b_1(n).
\]
Then $B(n/C)\le b(n)\le b_0(n)+B(n)+1$ for all large $n$.
\end{lemma}
\begin{proof}
The rule gives $e(n)\le\lceil B(n)\rceil$, hence the upper bound; and
the lower bound holds if $e(n)\ge B(n/C)$. Otherwise, every $\beta_i$
of weight in $(n/C,n]$ was retained; so all discarded $\beta_i$ of
weight at most $n$ have weight at most $\lfloor n/C\rfloor$, and
Lemma~\ref{lem:central} gives
\[
 b(n)\ge b_1(n)-b_1(\lfloor n/C\rfloor)\ge\tfrac34b_1(n)\ge B(n/C).
 \qedhere
\]
\end{proof}

\section{Dimension estimates}\label{sec:words}
We now estimate $b_0$ and $b_1$. Put
$R_m=1+\sum_{c(r)\le m}1/c(r)$, possibly infinite, and fix
$\varepsilon\in\{0,1\}$. We use the ring $\fA$, and the admissible words,
of Section~\ref{sec:monomial}.

\begin{lemma}\label{lem:words}
Consider the admissible words $x^{d_0}y\cdots x^{d_{k-1}}y$ of degree
$n$ with $d_0>d_i$ for all $i\ge1$. The classes of the corresponding
brackets $[y^{(d_0)},\dots,y^{(d_{k-1})}]$ in $\gr_n\m_\varepsilon$ are
linearly independent.
\end{lemma}
\begin{proof}
Order the words lexicographically, with $x<y$. In the free associative
algebra on $x,y$, the least word of $(\ad x)^ay$ is $x^ay$, with
coefficient one. Put
$Q_w=[(\ad x)^{d_0}y,\dots,(\ad x)^{d_{k-1}}y]$. In its expansion, the
only product beginning with $(\ad x)^{d_0}y$ is the product of the
$(\ad x)^{d_i}y$ in order, with coefficient one, and all words of the
other products begin with $x^jy$ for some $j<d_0$. So $w$ is the least word of $Q_w$, with
coefficient one, and the matrix $(\Lambda_{w'}(Q_w(t-1,y)))$, indexed by
the words of the statement, is unitriangular. In $\fA$ we have
$(T-1)u=[t-1,u]t^{-1}$; hence
$y^{(a)}\equiv(\ad(t-1))^ay\pmod{\varpi_\fA^{a+2}}$, and
$(\m_\varepsilon)_{\ge n+1}$ lies in $\varpi_\fA^{n+1}$. The bracket
$[y^{(d_0)},\dots,y^{(d_{k-1})}]$ is therefore congruent to $Q_w(t-1,y)$
modulo $\varpi_\fA^{n+1}$, and the functionals $\Lambda_{w'}$ of
Lemma~\ref{lem:functional} prove the independence.
\end{proof}

\begin{lemma}\label{lem:cost}
The part of length $k$ of $\gr_n\m_\varepsilon$ is zero unless
$kR_{k-1-\varepsilon}\le6n$, and has dimension at least
$\binom{\lfloor n/12\rfloor-1}{k-1}$ if $kR_{k-1-\varepsilon}\le n/12$.
\end{lemma}
\begin{proof}
Consider a nonzero left-normed bracket $[y^{(j_1)},\dots,y^{(j_k)}]$ of
weight $n=k+\sum_ij_i$ in $\m_\varepsilon$, and put $m=k-1-\varepsilon$.
Fix $r$ with $c(r)\le m$, write $N_r=\#\{i:j_i\ge r\}$, and let $P$ be
the span of $y_0,\dots,y_{r-1}$, which contains $y^{(j)}$ for all $j<r$. A
product of $c(r)+1$ elements of $P$ vanishes in $\fM_0$, and is
annihilated by $\cF_+$ in $\fM_1$. So products of $k$ elements of $P$
vanish in $\fM_\varepsilon$, whence $N_r\ge1$. Moreover, in each term of
$[z,v_1,\dots,v_{2c(r)+1}]$, at least $c(r)+1$ of the $v_i$ lie on one
side of $z$; so this bracket vanishes for $z\in\m_\varepsilon$ and
$v_i\in P$. Any $2c(r)+1$ consecutive entries among $j_2,\dots,j_k$
therefore include one that is at least $r$, and counting disjoint blocks
gives $N_r\ge\lfloor(k-1)/(2c(r)+1)\rfloor$. Together,
$k\le(2c(r)+1)(N_r+1)\le6c(r)N_r$. Summing $k/c(r)$ over these $r$ gives
\[
 k(R_m-1)\le6\sum_{r\ge1}N_r=6(n-k),
\]
so $kR_m\le6n$.

Conversely, suppose $kR_m\le n/12$. For each $r$ with $c(r)\le m$,
let $p_r$ be the largest power of two at most $c(r)$. Set
\[
 d_i=2\#\{r:c(r)\le m,\ p_r\mid i\},\qquad 1\le i<k.
\]
Every block of $c(r)$ consecutive positions contains a multiple of $p_r$.
At this position $d_i\ge2r$, since $p_1,\ldots,p_r$ all divide $p_r$.
Thus the tuple is admissible, and
\[
 \sum_i d_i=2\sum_{c(r)\le m}\left\lfloor\frac{k-1}{p_r}\right\rfloor
 \le4k\sum_{c(r)\le m}\frac1{c(r)}\le n/3.
\]
Write $h=\lfloor n/12\rfloor$. Increase the entries by arbitrary
nonnegative $e_i$ of sum less than $h$, then put
$d_0=n-k-\sum_{i\ge1}(d_i+e_i)$. Admissibility persists and
$d_0>n/2>d_i+e_i$. There are $\binom{h+k-2}{k-1}\ge\binom{h-1}{k-1}$
choices, each giving an independent symbol by Lemma~\ref{lem:words}.
\end{proof}

\section{The choice of \texorpdfstring{$c$}{c}}\label{sec:ranks}
Consider a concave function $\psi\colon[0,\infty)\to[0,\infty)$ with
$\psi(0)=0$ and $\psi(u)\le u/4$, such that $v\mapsto\psi(e^v)$ is
convex, and put $B=e^\psi$. For $j\ge1$, the function
$f_j(v)=\psi(e^v)-j(v+1-\log j)$ is convex, and
$f_j(\log j)=\psi(j)-j<0$. So the equation
\begin{equation}\label{eq:crossing}
 \psi(a)=j\log(ea/j),\qquad a>j,
\end{equation}
has at most one solution $a_j$, and $f_j$ is negative on
$[\log j,\log a_j)$ and positive beyond. Put $a_j=\infty$ if there is no solution. Put $\lambda_j=a_j/j$. Since $\psi(a_j)\le j\lambda_j/4$, while
$\log(e\lambda)\ge1>\lambda/4$ for $1\le\lambda<4$, we have
$\lambda_j\ge4$. By concavity, $\psi(jx)/j$ is nonincreasing in $j$, so
the inequality $\psi(jx)/j<\log(ex)$, which holds for $1\le x<\lambda_j$,
persists for larger $j$. Thus $\lambda_j$ is nondecreasing.

Set $\lambda_0=0$. Form $c$ by listing each $j\ge1$, in order, with multiplicity
\[
 j(\lfloor\lambda_j\rfloor-\lfloor\lambda_{j-1}\rfloor)
   +\mathbf{1}_{\{j\text{ is a power of }2\}}.
\]
If $\lambda_j=\infty$ for the first time, repeat $j$ forever. The powers of $2$ make $c$
an infinite sequence when the $\lambda_j$ stay bounded. Then
$R_m=1+\lfloor\lambda_m\rfloor+\sum_{2^p\le m}2^{-p}$, so
\begin{equation}\label{eq:R}
 \lambda_m<R_m<2\lambda_m\qquad(m\ge1,\ \lambda_m<\infty),
\end{equation}
and $R_m=\infty$ when $\lambda_m=\infty$.
Set $\kappa(u)=\#\{j\ge1:a_j\le u\}$. As $a_j=j\lambda_j\ge4j$ is nondecreasing, we have $\kappa(u)\le u/4$, and $a_j\le u$ exactly when
$j\le\kappa(u)$. The signs of $f_\kappa$ and $f_{\kappa+1}$ at $\log u$
give, for $u\ge2$ and $\kappa=\kappa(u)$,
\begin{equation}\label{eq:entropy}
 \kappa\log(eu/\kappa)\le\psi(u)<(\kappa+1)\log\bigl(eu/(\kappa+1)\bigr),
\end{equation}
where the left side is $0$ if $\kappa=0$.

\begin{proposition}\label{prop:ranks}
For this $c$ and $B$, there is $C$ with $B(n/C)\le b(n)\le3B(6n)$ for
all large $n$.
\end{proposition}
\begin{proof}
For integers $v\ge2$ put
\[
 \Sigma_\varepsilon(v)=\sum_{i=0}^{\kappa(v)+\varepsilon}\binom{v-1}{i}.
\]
We claim that for $m=\lfloor n/72\rfloor$ and large $n$,
\begin{equation}\label{eq:sandwich}
 \Sigma_\varepsilon(m)\le b_\varepsilon(n)\le \Sigma_\varepsilon(6n).
\end{equation}
Indeed write $j=k-1-\varepsilon$. If length $k$ occurs and $j\ge1$,
Lemma~\ref{lem:cost} and \eqref{eq:R} give $a_j<kR_j\le6n$.
Counting brackets of each length gives the upper bound. Conversely,
if $1\le j\le\kappa(m)$, then $k\le3j$ and $kR_j<6a_j\le n/12$.
For $j\le0$ we have $kR_j=k\le2$. The lower bound now follows from
the same lemma.

The elementary estimate $\sum_{i=0}^J\binom{v-1}{i}\le(ev/J)^J$
for $1\le J\le v$ and \eqref{eq:entropy} give $\Sigma_0(v)\le B(v)$,
also when $\kappa(v)=0$. Setting $J=\kappa(v)+1\ge1$ gives, for large $v$,
\[
 \max\{\Sigma_1(v),B(v)\}\le(ev/J)^J
 \le\tfrac14\binom{16v-1}{J}\le\tfrac14 \Sigma_1(16v),
\]
since $\binom{l}{J}\ge(l/J)^J$. Choose $C$ so large that
$16v\le m$ for $v=6\lceil n/C\rceil$ and all large $n$. By
\eqref{eq:sandwich} and monotonicity of $\Sigma_1$, this gives
\[
 b_1(n)\ge4\max\{b_1(\lfloor n/C\rfloor),B(n/C)\}.
\]
Lemma~\ref{lem:select} gives the lower bound on $b(n)$, and the upper
bound follows from $b_0(n)\le \Sigma_0(6n)\le B(6n)$.
\end{proof}

\begin{proof}[Proof of Theorem~\ref{thm:main}]
Put $\mu=\max(1,4\eta(1))$ and $\psi(u)=\log B(1+u/\mu)$ for $u\ge0$.
Then $\psi(0)=0$, and $\psi'(u)=\eta(1+u/\mu)/(\mu+u)$ is nonincreasing
and at most $\frac14$, while $u\psi'(u)$ is the product of the
nondecreasing functions $u/(\mu+u)$ and $\eta(1+u/\mu)$. So $\psi$ is as
above, and $B(u/\mu)\le e^{\psi(u)}\le B(2u/\mu)$ for $u\ge\mu$.
Construct $c$ from $\psi$ as above, and $G$ from $c$ and $e^\psi$ as
in Section~\ref{sec:construction}. Proposition~\ref{prop:ranks} and
Lemma~\ref{lem:exact} give the required bounds, with some $D$.
\end{proof}

\begin{remark}\label{rem:nilpotent}
If $B(u)\le u^d$ for some $d$ and all large $u$, the subgroup
$G\cap\exp\m$ of the group in this proof is nilpotent. Indeed, for any integer $j>d$, $f_j(v)\to-\infty$ as $v\to\infty$.
Convexity and $f_j(\log j)<0$ give $a_j=\infty$. Thus $c$ is bounded by $j$, and
all products of $j+2$ generators then vanish in $\fM_1$, so $\m_1$ is
nilpotent.
\end{remark}

\section{Upper bounds in positive characteristic}\label{sec:upper}
We end with a criterion, independent of the previous sections, which
ensures that a group has algebraic growth at most $\exp(n^\alpha)$ for
some $\alpha<1$, over fields of positive characteristic. It applies to
many self-similar groups; see Examples~\ref{ex:branch}
and~\ref{ex:quadratic}.

Fix a prime $p$. For a group $L$, with augmentation ideal
$\varpi\subset\mathbb F_pL$, the \emph{dimension subgroups}
$D_n(L)=\{g\in L:g-1\in\varpi^n\}$ form a descending series of normal
subgroups of $L$, and $D_2(L)$ contains $[L,L]L^p$.

\begin{lemma}\label{lem:dim}
\begin{enumerate}
\item Every homomorphism $L\to L'$ maps $D_n(L)$ into $D_n(L')$.
\item If a subgroup $L$ of a group $H$ is contained in $D_m(H)$, then
  $D_n(L)\le D_{mn}(H)$.
\end{enumerate}
\end{lemma}
\begin{proof}
The linear extension of a homomorphism $L\to L'$ maps the augmentation
ideal of\/ $\mathbb F_pL$ into that of\/ $\mathbb F_pL'$, and therefore
preserves their powers. For the second claim, the augmentation ideal of\/
$\mathbb F_pL$ is spanned by the $g-1$ with $g\in L$, and these all
belong to the $m$th power of the augmentation ideal of\/ $\mathbb F_pH$.
\end{proof}
In particular, $D_n(L)$ is invariant under all automorphisms of $L$, and
$D_n(L)\le D_n(L')$ whenever $L\le L'$.

\begin{lemma}\label{lem:index}
Consider a group $G$ and $\beta\ge0$ such that
$\log[G:D_n(G)]\preccurlyeq n^\beta$. Then
$\log\gamma_{\mathbb F_p}(n)\preccurlyeq n^{(\beta+1)/(\beta+2)}$.
\end{lemma}
\begin{proof}
The quotients $D_i(G)/D_{i+1}(G)$ are elementary abelian $p$-groups, of
rank $r_i\preccurlyeq i^\beta$. By Quillen's
theorem~\cite{quillen:ab}, the algebra $\gr_\varpi\mathbb F_pG$ is the
restricted enveloping algebra of their direct sum, so
\[
 \sum_{n\ge0}\dim(\varpi^n/\varpi^{n+1})z^n
 =\prod_{i\ge1}\Bigl(\frac{1-z^{pi}}{1-z^i}\Bigr)^{r_i},
\]
whose coefficients are at most those of\/ $\prod_i(1-z^i)^{-r_i}$. Put
$\ell(t)=-\log(1-e^{-t})$. For all $s\in(0,1]$ we get
\[
 \log\gamma_{\mathbb F_p}(n)\le sn+\sum_{i\ge1}r_i\ell(si),\qquad
 \sum_{i\ge1}r_i\ell(si)\preccurlyeq\sum_{i\ge1}i^\beta\ell(si)
 \preccurlyeq s^{-\beta-1},
\]
by comparison with the convergent integral
$\int_0^\infty y^\beta\ell(y)\,dy$. Take $s=n^{-1/(\beta+2)}$.
\end{proof}

\begin{theorem}\label{thm:upper}
Consider a group $G$, a normal subgroup $H$ of finite index, and an
endomorphism $\sigma$ of $H$. Set $N_0=H$, and let $N_{k+1}$ be the
normal closure of $\sigma(N_k)$ in $G$. Assume that there are $c,d\ge1$
and $r\ge1$ such that
\begin{enumerate}
\item $[G:N_k]\le c^{d^k}$ for all $k\ge0$;
\item $N_r\le[H,H]H^p$.
\end{enumerate}
Then $N_{rj}\le D_{2^j}(G)$ for all $j\ge0$, and
$\log\gamma_{\mathbb F_p}(n)\preccurlyeq n^\alpha$ for some $\alpha<1$
depending only on $d$ and $r$.
\end{theorem}
\begin{proof}
The $N_k$ are normal subgroups of $G$ contained in $H$. We first show
that $N_k\le D_m(H)$ implies $N_{k+j}\le D_m(N_j)$ for all $j\ge0$. This
holds for $j=0$. If $N_{k+j}\le D_m(N_j)$, then $\sigma$ maps $N_{k+j}$
into $D_m(N_{j+1})$, by Lemma~\ref{lem:dim} applied to
$\sigma\colon N_j\to N_{j+1}$. Now $D_m(N_{j+1})$ is normal in $G$,
because it is invariant under the automorphisms of the normal subgroup
$N_{j+1}$; so it contains $N_{k+j+1}$.

We deduce $N_{rj}\le D_{2^j}(H)$ by induction on $j$, the case $j=0$
being clear. If $N_{rj}\le D_{2^j}(H)$, then
\[
 N_{rj+r}\le D_{2^j}(N_r)\le D_{2^j}(D_2(H))\le D_{2^{j+1}}(H),
\]
by the previous paragraph, the second assumption, and
Lemma~\ref{lem:dim}. Since $D_{2^j}(H)\le D_{2^j}(G)$, this proves the
first claim. Given $n\ge1$, put $j=\lceil\log_2n\rceil$. Then
\[
 [G:D_n(G)]\le[G:N_{rj}]\le c^{d^{rj}}\quad\text{and}\quad
 d^{rj}\le d^rn^{r\log_2d},
\]
so Lemma~\ref{lem:index} applies with $\beta=r\log_2d$.
\end{proof}

The first assumption is satisfied by many groups acting on rooted trees,
as we will see below:

\begin{proposition}\label{prop:index}
In the setting of Theorem~\ref{thm:upper}, suppose that there are a
subgroup $M$ of $H$ and elements $u_1,\dots,u_d\in G$ such that the
subgroups $u_i^{-1}\sigma(M)u_i$ commute pairwise, their product $P$ is
normalized by $\sigma(H)$, and $\sigma(H)P$ has finite index in $H$. Then
\[
 [H:N_{k+1}]\le[H:\sigma(H)P]\,[H:N_k]^{d+1}\quad\text{for all }k\ge0,
\]
so $[G:N_k]\le c^{(d+1)^k}$ with $c=[G:H]\,[H:\sigma(H)P]$.
\end{proposition}
\begin{proof}
The group $N_{k+1}$ contains $\sigma(N_k)$ and the subgroups
$u_i^{-1}\sigma(N_k\cap M)u_i$, whose product we call $P_k$. The map
$M^d\to P$ given by
$(m_1,\dots,m_d)\mapsto\prod_iu_i^{-1}\sigma(m_i)u_i$ is a surjective
homomorphism, and maps $(N_k\cap M)^d$ onto $P_k$; so
$[P:P_k]\le[M:N_k\cap M]^d\le[H:N_k]^d$. Choose representatives $h_j$ of
the cosets of $N_k$ in $H$, and $q_l$ of the cosets of $P_k$ in $P$.
Every element of $\sigma(H)P$ may be written $\sigma(h_jn)q$ with
$n\in N_k$ and $q\in P$. Write $\sigma(n)q\sigma(n)^{-1}=q_lq'$ with
$q'\in P_k$. Then
\[
 \sigma(h_jn)q=\sigma(h_j)q_l\cdot q'\sigma(n)\in\sigma(h_j)q_lN_{k+1}.
\]
So $\sigma(H)P$ meets at most $[H:N_k]^{d+1}$ cosets of $N_{k+1}$, which
gives the inequality. The last claim follows by induction.
\end{proof}

For the examples, consider the rooted tree $X^*$ on a finite alphabet
$X$. An automorphism $g$ of $X^*$ has \emph{sections} $g@x$, for
$x\in X$, which are the automorphisms defined by $g(xv)=g(x)\,(g@x)(v)$.
For a group $K$ of automorphisms, write $K^X$ for the group of
automorphisms that fix $X$ and have all their sections in $K$, and
$K^{X^{k+1}}=(K^{X^k})^X$.

\begin{example}[Regular branch groups]\label{ex:branch}
Consider a group $G$ of automorphisms of $X^*$ that is transitive on
$X^k$ for all $k$ and contains the sections of its elements. Consider
also a normal subgroup $K$ of finite index in $G$ such that $K^X$ is
contained in $K$, with finite index. Fix $x\in X$, and for
$g\in K$ write $\sigma(g)$ for the element of $K^X$ with section $g$ at
$x$ and trivial sections elsewhere. For each $y\in X$ choose $u_y\in G$ with $u_y(y)=x$;
then $u_y^{-1}\sigma(K)u_y$ consists of the elements of $K^X$ with
trivial sections outside $y$. Proposition~\ref{prop:index} therefore
applies to $H=M=K$, with $P=K^X=\sigma(K)P$; and $N_k=K^{X^k}$, by
transitivity. The second assumption of Theorem~\ref{thm:upper} reads
$K^{X^r}\le[K,K]K^p$. Since $K^{X^r}$ fixes $X^r$, it holds as soon as
$[K,K]K^p$ contains the stabilizer of $X^r$ in $G$ for some $r$; in
particular, if $G$ is finitely generated and has the congruence subgroup
property. This covers the Grigorchuk group for $p=2$ and the
Gupta--Sidki group for $p=3$; see~\cite{bartholdi-g-s:bg}.
\end{example}

\begin{example}[Quadratic polynomials]\label{ex:quadratic}
Take $X=\{0,1\}$, write $(g_0,g_1)$ for the automorphism that fixes $X$
and has sections $g_0,g_1$, and write $s$ for the automorphism that
switches $0v$ and $1v$ for all $v$. Consider the group $G$ generated by
automorphisms $g_1,\dots,g_n$ with
\[
 g_1=(1,g_n)s,\qquad g_{i+1}\in\{(g_i,1),(1,g_i)\}\quad\text{for }1\le i<n.
\]
These are the iterated monodromy groups of the quadratic polynomials
whose critical point has period $n$; see~\cite{bartholdi-n:mandelbrot1}.
For $n=2$ one obtains the Basilica group, which has exponential word
growth~\cite{grigorchuk-z:torsionfree}. Assume that there is a
homomorphism $\varepsilon\colon G\to\Z$ mapping $g_n$ to $1$ and the
other $g_i$ to $0$, which is the case if the abelianization of $G$ is
free on the $g_i$; and write $M$ for its kernel.

We have $g_1^2=(g_n,g_n)$, and $g_1^{-1}(h,1)g_1=(1,h)$ for all $h$; so
$G$ contains $(1,g_i)$ for all $i<n$. Therefore
\[
 \sigma(g)=(g_n^{\varepsilon(g)},g)
\]
defines an endomorphism $\sigma$ of $G$, with $\sigma(g_n)=g_1^2$, and
with $\sigma(g_i)$ conjugate to $g_{i+1}$ for $i<n$. The subgroups
$\sigma(M)=1\times M$ and $g_1\sigma(M)g_1^{-1}=M\times1$ commute, and
their product $P=M\times M$ is normalized by $\sigma(G)$. The group
$\sigma(G)P$ contains $g_1^2$, and contains $g_2,\dots,g_n$ because
$g_i\in M$ for all $i<n$. As $P$ is normalized by $g_1$, the group
$\sigma(G)P$ contains the stabilizer of $X$ in $G$, which has index
$2$.
Proposition~\ref{prop:index} therefore applies to $H=G$, with $d=2$.
Here $N_k$ is the normal closure of $\sigma^k(G)$, and $\sigma^n$ maps
each $g_i$ to a conjugate of a square; so $N_n\le[G,G]G^2$. By
Theorem~\ref{thm:upper}, we have
$\log\gamma_{\mathbb F_2}(m)\preccurlyeq m^\alpha$ for some $\alpha<1$
depending only on $n$.
\end{example}

\section*{Use of AI tools}
Large language models (Claude, by Anthropic, and GPT, by OpenAI) were
used extensively in the preparation of this article: in developing,
checking and simplifying the constructions and proofs, and in drafting
and editing the text. No part of the article was verified by a proof
assistant. The author takes full responsibility for its content.


\begin{bibdiv}
\begin{biblist}
\bib{bartholdi-n:mandelbrot1}{article}{
  author={Bartholdi, Laurent},
  author={Nekrashevych, Volodymyr V.},
  title={Iterated Monodromy Groups of Quadratic Polynomials, I},
  journal={Groups Geom. Dyn.},
  volume={2},
  date={2008},
  number={3},
  pages={309\ndash 336},
  issn={1661-7207},
  review={\MR {2415302 (2009d:37074)}},
  doi={10.4171/GGD/42},
  eprint={arXiv:math/0611177},
}

\bib{bartholdi-g:lie}{incollection}{
  author={Bartholdi, Laurent},
  author={Grigorchuk, Rostislav I.},
  title={Lie methods in growth of groups and groups of finite width},
  conference={ title={Computational and geometric aspects of modern algebra (Edinburgh, 1998)}, },
  book={ series={London Math. Soc. Lecture Note Ser.}, volume={275}, publisher={Cambridge Univ. Press}, place={Cambridge}, },
  date={2000},
  pages={1\ndash 27},
  review={\MR {1776763 (2001h:20046)}},
  doi={10.1017/CBO9780511600609.002},
  eprint={arXiv:math/0002010},
}

\bib{bartholdi-g-s:bg}{article}{
  author={Bartholdi, Laurent},
  author={Grigorchuk, Rostislav I.},
  author={{\v {S}}uni{\'k}, Zoran},
  title={Branch groups},
  conference={ title={Handbook of algebra, Vol. 3}, },
  book={ publisher={North-Holland}, place={Amsterdam}, },
  date={2003},
  pages={989\ndash 1112},
  review={\MR {2035113 (2005f:20046)}},
  doi={10.1016/S1570-7954(03)80078-5},
  eprint={arXiv:math/0510294},
}

\bib{ershov:gssurvey}{article}{
  author={Ershov, Mikhail},
  title={Golod-Shafarevich groups: a survey},
  journal={Internat. J. Algebra Comput.},
  volume={22},
  date={2012},
  number={5},
  pages={1230001, 68},
  issn={0218-1967},
  doi={10.1142/S0218196712300010},
  eprint={arXiv:1206.0490},
}

\bib{greenfeld:gaps}{article}{
  author={Greenfeld, Be'eri},
  title={Gaps and approximations in the space of growth functions},
  journal={Selecta Math. (N.S.)},
  volume={29},
  date={2023},
  number={4},
  pages={Paper No. 62, 34},
  eprint={arXiv:2211.00949},
}

\bib{greenfeld:liejordan}{article}{
  author={Greenfeld, Be'eri},
  title={On the growth of Lie algebras and Jordan algebras},
  date={2026},
  eprint={arXiv:2609.12852},
}

\bib{grigorchuk:hp}{article}{
  author={Grigorchuk, Rostislav~I.},
  title={On the Hilbert-Poincar\'e series of graded algebras that are associated with groups},
  date={1989},
  issn={0368-8666},
  journal={{\cyreight Mat. Sb.}},
  volume={180},
  number={2},
  pages={207\ndash 225, 304},
  note={English translation: {Math. USSR-Sb. \textbf {66} (1990), no.~1, 211\ndash 229}},
  review={\MR {90j:20063}},
}

\bib{grigorchuk-z:torsionfree}{article}{
  author={Grigorchuk, Rostislav~I.},
  author={{\.Z}uk, Andrzej},
  title={On a torsion-free weakly branch group defined by a three state automaton},
  date={2002},
  issn={0218-1967},
  journal={Internat. J. Algebra Comput.},
  volume={12},
  number={1-2},
  pages={223\ndash 246},
  note={International Conference on Geometric and Combinatorial Methods in Group Theory and Semigroup Theory (Lincoln, NE, 2000)},
  review={\MR {2003c:20048}},
}

\bib{milnor:solvable}{article}{
  author={Milnor, John~W.},
  title={Growth of finitely generated solvable groups},
  date={1968},
  journal={J. Differential Geom.},
  volume={2},
  pages={447\ndash 449},
}

\bib{petrogradsky:growth2}{article}{
  author={Petrogradski{\u \i }, Victor~M.},
  title={Intermediate growth in Lie algebras and their enveloping algebras},
  date={1996},
  issn={0021-8693},
  journal={J. Algebra},
  volume={179},
  number={2},
  pages={459\ndash 482},
  review={\MR {96m:17018}},
}

\bib{petrogradsky:polynilpotent}{article}{
  author={Petrogradski{\u \i }, Victor~M.},
  title={Growth of finitely generated polynilpotent Lie algebras and groups, generalized partitions, and functions analytic in the unit circle},
  date={1999},
  issn={0218-1967},
  journal={Internat. J. Algebra Comput.},
  volume={9},
  number={2},
  pages={179\ndash 212},
  review={\MR {1 703 073}},
}

\bib{quillen:ab}{article}{
  author={Quillen, Daniel~G.},
  title={On the associated graded ring of a group ring},
  date={1968},
  journal={J. Algebra},
  volume={10},
  pages={411\ndash 418},
}

\bib{segal:polycyclic}{book}{
  author={Segal, Daniel},
  title={Polycyclic groups},
  series={Cambridge Tracts in Mathematics},
  volume={82},
  publisher={Cambridge University Press},
  address={Cambridge},
  date={1983},
}

\bib{svarts:growth}{article}{
  author={{\v S}varc, Albert~S.},
  title={A volume invariant of coverings},
  language={Russian},
  date={1955},
  journal={Dokl. Akad. Nauk SSSR},
  number={105},
  pages={32\ndash 34},
}

\bib{vershik:amenability}{article}{
  author={Vershik, Anatoly~M.},
  title={Amenability and approximation of infinite groups},
  note={Selected translations},
  journal={Selecta Math. Soviet.},
  volume={2},
  date={1982},
  number={4},
  pages={311\ndash 330},
  issn={0272-9903},
  review={\MR {721030 (86g:43006)}},
}

\bib{wolf:solvable}{article}{
  author={Wolf, Joseph~A.},
  title={Growth of finitely generated solvable groups and curvature of Riemanniann manifolds},
  date={1968},
  journal={J. Differential Geom.},
  volume={2},
  pages={421\ndash 446},
}

%\bibselect{math}
\end{biblist}
\end{bibdiv}
\end{document}